\RequirePackage{silence}
\documentclass[a4paper,USenglish,cleveref,autoref]{lipics-v2021}
\usepackage{mathtools}
\usepackage{amsfonts}
\usepackage{amssymb}
\usepackage{faktor}

\usepackage[ruled,linesnumbered,vlined]{algorithm2e}

\SetKwFunction{MakeForest}{MakeForest}
\SetKwFunction{Link}{Link}
\SetKwFunction{Cut}{Cut}
\SetKwFunction{PathMax}{PathMax}
\SetKwFunction{MST}{MST}
\SetKwFunction{EMST}{EMST}
\SetKwFunction{Del}{Del}
\DontPrintSemicolon

\newcommand{\s}{\mathrm{sl}}

\DeclareMathOperator{\Fin}{Fin}
\DeclareMathOperator{\proj}{proj}

\usepackage{tikz-cd}
\usepackage{quiver}
\usepackage{graphicx}
\usepackage{tikz} % for commutative diagrams
\usetikzlibrary{matrix,arrows,decorations.pathmorphing}

\hideLIPIcs  %uncomment to remove references to LIPIcs series (logo, DOI, ...), e.g. when preparing a pre-final version to be uploaded to arXiv or another public repository

\title{Geometry of correlations} %TODO Please add

\author{Wojciech Chach\'olski}{Department of Mathematics, KTH Royal Institute of Technology, Sweden} {wojtek@kth.se}{https://orcid.org/0000-0001-5459-3161}{Partially supported by the Wallenberg AI, Autonomous Systems and
Software Program (WASP) funded by the Knut and Alice Wallenberg Foundation.}%TODO mandatory, please use full name; only 1 author per \author macro; first two parameters are mandatory, other parameters can be empty. Please provide at least the name of the affiliation and the country. The full address is optional. Use additional curly braces to indicate the correct name splitting when the last name consists of multiple name parts.

\author{G\"osta Kamp}{Department of Mathematics, KTH Royal Institute of Technology, Sweden}{gostakamp@gmail.com}{}{}

\author{Barbara I. Mahler}{Karolinska Institute, Stockholm, Sweden}{barbara.mahler@ki.se}{https://orcid.org/0000-0002-4693-1420}{Funded by the Swedish Foundation for Strategic Research (SSF).}

\author{Filip Northman}{Department of Mathematics, KTH Royal Institute of Technology, Sweden}{filip.northman@gmail.com}{}{Partially supported by the Digital Futures Summer Research Internship Program.}

\author{Bj\"orn H. Wehlin}{Department of Mathematics, KTH Royal Institute of Technology, Sweden} {bwehlin@kth.se}{https://orcid.org/0000-0002-2114-1000}{Partially supported by the Wallenberg AI, Autonomous Systems and
Software Program (WASP) funded by the Knut and Alice Wallenberg Foundation.}

\authorrunning{W. Chach\'olski, G. Kamp, B. I. Mahler, F. Northman, and B. H. Wehlin} %TODO mandatory. First: Use abbreviated first/middle names. Second (only in severe cases): Use first author plus 'et al.'

\Copyright{Wojciech Chach\'olski, G\"osta Kamp, Barbara I. Mahler,  Filip Northman, and Bj\"orn H. Wehlin} %TODO mandatory, please use full first names. LIPIcs license is "CC-BY";  http://creativecommons.org/licenses/by/3.0/

  %TODO mandatory; please add comma-separated list of keywords

\category{} %optional, e.g. invited paper

\relatedversion{} %optional, e.g. full version hosted on arXiv, HAL, or other respository/website
\nolinenumbers %uncomment to disable line numbering

\EventEditors{John Q. Open and Joan R. Access}
\EventNoEds{2}
\EventLongTitle{42nd Conference on Very Important Topics (CVIT 2016)}
\EventShortTitle{CVIT 2016}
\EventAcronym{CVIT}
\EventYear{2016}
\EventDate{December 24--27, 2016}
\EventLocation{Little Whinging, United Kingdom}
\EventLogo{}
\SeriesVolume{42}
\ArticleNo{23}
\begin{document}

\maketitle
\hypersetup{pdfsubject={Preprint: Geometry of correlations}}
\begin{abstract}
A pair of vectors $x, y$ in $\mathbb{R}^n$ can be identified with the $n$-element point cloud $\{(x_i, y_i)\}_{i=1}^n$ of the plane. We study the kernel of the map induced in persistent homology by projecting this set onto the diagonal, for various choices of scalar product on the plane. Taking the stable rank of this kernel, a stabilization of its minimal number of generators, yields a generalized premetric on $\mathbb{R}^n$. We give an efficient algorithm for computing it, demonstrate its use, show experimentally that it often satisfies the triangle inequality, and relate it to the Pearson correlation. 

\end{abstract}

\section{Aim}
We show how \emph{homological modeling} produces a rich family of
\emph{generalized premetrics} on $\mathbb{R}^n$.
We give an $O(n^2)$ algorithm for the general case which we improve to $O(n\log n)$
in the main case of interest in this paper. Both of these algorithms
use  $O(n)$ space. This is a considerable improvement on previous approaches, although these apply to more general situations than what we consider here.  
We have implemented our algorithms in the
\emph{StableBear} package (\url{https://stablebear.org}).

This article is restricted to premetrics, which encode relations between
pairs of elements in $\mathbb{R}^n$. By converting each such pair into a point cloud in
$\mathbb{R}^2$, we take advantage of the geometry of the plane. We show
that the resulting premetrics are \emph{ample} in the sense that they characterize  finite subsets of
$\mathbb{R}^2$ in general position. We also observe experimentally that these
premetrics satisfy the triangle inequality surprisingly often.

The same strategy can be used to encode relations among any number $\ell$
of quantities by converting them into point clouds in $\mathbb{R}^\ell$.
This generalization is a subject of ongoing research.

% Codon suggestion:
% This article focuses on premetrics that encode relations between pairs of
% measured quantities. We represent each paired observation as a point in
% $\mathbb{R}^2$ and use the geometry of the resulting point cloud to define
% these premetrics. More generally, joint observations of $\ell$ quantities
% form a point cloud in $\mathbb{R}^{\ell}$. We are investigating how the
% geometry of such clouds can capture relations among all $\ell$ quantities.

\section{Homological modeling}
Persistence modules, finitely presented functors from the poset $[0,\infty)$
to vector spaces, are well suited to describing the geometry of data for
three reasons. First, they are convenient to encode homological changes, which makes
them the central tool of Topological Data Analysis (TDA). Second, their
algebra is simple enough to allow efficient algorithms for calculating invariants such as
barcodes. Third, they carry a rich family of distances compatible with this
algebra, parametrized by positive locally integrable functions $f\colon(0,\infty)\to(0,\infty)$ called {\em densities}~\cite{MR4057607,
gäfvert2021stableinvariantsmultiparameterpersistence, MR3735858,
agerberg2026choosinggeometryvaluationsnorms}. This compatibility makes
{\em hierarchical stabilization}~\cite{MR4057607} computable~\cite{MR4057607, MR4799025, MR3735858}.
Given a distance and an algebraic invariant, hierarchical stabilization
produces a continuous map from persistence modules to $L_2([0,\infty))$ that
records
how the invariant changes across the neighborhoods defined by the
distance. Applied to the minimal number of generators $\beta_0$ with density
$f$, it yields the stable rank
\[\widehat{\beta_0}\bigl(\bigoplus [b_i,e_i)\bigr)(t) = \#\{i\ |\  F(e_i)-F(b_i) > t\},\] where $F'=f$
~\cite{MR4057607}. Invariants obtained in this way capture part of the geometry that the distance induces on
persistence modules. This matters in TDA, which studies distributions of
random persistence modules rather than individual ones. Here algebra and
geometry are tightly linked: persistence modules $V$ and $W$ are isomorphic,
that is, they have the same barcode, if and only if
$\widehat{\beta_0} V = \widehat{\beta_0}W$ for every density
$f$~\cite{MR4057607}. So the way the minimal number of generators changes
across a module's neighborhoods determines its barcode.

Integrating stable ranks gives many real valued invariants, and hence random variables, on 
persistence modules: $V\mapsto \int \widehat{\beta_0}V\,\phi dt$. For example, the 
{\em total persistence} $\int \dim V\,dt$~\cite{MR2594441} equals $\int \widehat{\beta_0}V\,dt$, where $\widehat{\beta_0}$ is taken with respect to the standard distance, the one associated with the 
constant density $1$~\cite{MR4057607}. So although the dimension function is not continuous, its integral is, because it can be computed from a continuous invariant $\widehat{\beta_0}$. Both the dimension function and its integral are rather weak invariants since they are additive: for an exact sequence of persistence modules $0\to V\to W\to U\to 0$ we have $\dim W=\dim V+\dim U$, and therefore $\int \dim W\,dt=\int \dim V\,dt+\int \dim U\,dt$. Consequently, they  cannot distinguish an extension from a direct sum. The stable rank $\widehat{\beta_0}$, by contrast, is not additive even for the standard distance, and neither are its integrals against generic $\phi$. These invariants therefore capture finer information about the geometry of neighborhoods of persistence modules.

\section{Persistent kernel and its computation}
\label{sec:kernel}
By a distance on a set $X$ we mean a function
$d\colon X\times X\to[0,\infty)$ such that $d(x,y)=d(y,x)$ and $d(x,x)=0$
for all $x,y\in X$. If \(d\) and \(d'\) are two distances on $X$ satisfying  $d\geq d'$, then there is  an inclusion  of Vietoris-Rips complexes 
$\text{VR}_\bullet(X,d)\subset \text{VR}_\bullet(X,d')$.
Applying $\pi_0$ and then taking the $\mathbf K$ vector spaces generated by the obtained sets, if $X$ is finite,   a  map of persistent vector spaces is formed (finiteness of $X$ assures finite presentation of the functors):
\[\bigl(H_0\text{VR}_\bullet(X,d)\to 
H_0\text{VR}_\bullet(X,d')\bigr)=
{\mathbf K}\pi_0\bigl(\text{VR}_\bullet(X,d)\subset \text{VR}_\bullet(X,d')\bigr)\]

In this section we give an algorithm computing the barcode of the persistent module:
\[\mathcal{K}_X(d,d')\coloneqq \ker\bigl(H_0\text{VR}_\bullet(X,d)\to 
H_0\text{VR}_\bullet(X,d')\bigr)\]
We are going to refer to this persistent module as the {\em persistent kernel} of $d\geq d'$.
 
For example, let $d_{\s}$ be the single-linkage modification of $d$
given by the formula:
\[d_{\s}(x,y)\coloneqq \text{min}\{t\ |\ x,y\text{ are in the same connected component of }\text{VR}_t(X,d)\}\]
In this case $\pi_0\bigl(\text{VR}_\bullet(X,d)\subset\text{VR}_\bullet(X,d_\s)\bigr)$ is an isomorphism and  $\mathcal{K}_X(d,d_\s)=0$.

By construction, the sequence
$
0 \to \mathcal{K}_X(d,d') \to H_0\mathrm{VR}_\bullet(X,d) \to H_0\mathrm{VR}_\bullet(X,d') \to 0
$
is exact.  Thus, for the constant density $1$, since the integral of $\widehat{\beta_0}$ coincides with  the integral of the dimension function, we get:
\[
\int \widehat{\beta_0}\,\mathcal{K}_X(d,d')\,dt = \int \Bigl(\widehat{\beta_0}\,H_0\mathrm{VR}_\bullet(X,d)- \widehat{\beta_0}\,H_0\mathrm{VR}_\bullet(X,d')\Bigr)\,dt.
\]
This equality may fail, however, for other densities. Moreover, even for density $1$, 
the invariant $\widehat{\beta_0}$  itself is not additive and in general:
\[
\widehat{\beta_0}\,\mathcal{K}_X(d,d') \neq \widehat{\beta_0}\,H_0\mathrm{VR}_\bullet(X,d) - \widehat{\beta_0}\,H_0\mathrm{VR}_\bullet(X,d').
\]
Thus $\widehat{\beta_0}\,\mathcal{K}_X(d,d')$ captures more information about the  map 
$H_0\mathrm{VR}_\bullet(X,d)\to H_0\mathrm{VR}_\bullet(X,d')$ than just its domain and
range alone.

Persistent kernels were studied in much greater generality
in~\cite{MR2807543}, together with persistent cokernels and images.
Since then, significant progress has been made on both theory and practice~\cite{MR4977188, dimontesano2024chromatictopologicaldataanalysis, bauer2025efficient}.

\subsection{Identifying two points}
For  \(a,b\) in $X$, let \(X_{a\equiv b}\) denote the quotient set
obtained by identifying \(a\) and \(b\). We write \([x]\) for the image of
\(x\) in the quotient:  \([a]=[b]=\{a,b\}\), while \([x]=\{x\}\) for
\(x\notin\{a,b\}\).

A distance  $d$ on $X$ leads to a distance
\[
\overline{d}(p,q)
=
\min\{d(x,y)\mid x\in p,\ y\in q\}
\]
on \(X_{a\equiv b}\). Note that if  $d\geq d'$ on $X$, then
$\overline{d}\geq \overline{d'}$ on
\(X_{a\equiv b}\).

The key step in our algorithm for computing the bar decomposition of $\mathcal{K}_X(d,d')$ is
\begin{lemma}\label{lem:splitbar}
Let $d\geq d'$ be distances on a finite set $X$.
Choose  $a\not=b$ in $X$ for which  the distance $d'$  is minimized among such pairs. Then
$\mathcal{K}_X(d,d')$ is isomorphic to\quad
\[
[d'_{\s}(a,b),\,  d_{\s}(a,b))\oplus \mathcal{K}_{X_{a\equiv b}}(\overline{d},\overline{d'}).
\]
\end{lemma}
\begin{proof}
The quotient map 
$X\to X_{a\equiv b}$ induces an exact sequence
\[\begin{tikzcd}
 0\ar{r} & {\bigl[}0,\,d_{\s}(a,b)\bigr)\ar{r} &
 H_0\text{VR}_{\bullet}(X,d)\ar{r} &
 H_0\text{VR}_{\bullet}(X_{a\equiv b},\overline{d})\ar{r} & 0.
\end{tikzcd}\]

To see this observe that the map 
 $H_0\text{VR}_{\bullet}(X,d)\to H_0\text{VR}_{\bullet}(X_{a\equiv b},\overline{d})$ at $t=0$ identifies the components containing $a$ and $b$, and is injective on all other components. Thus this kernel is generated by 
  the difference between the homology classes generated by $a$ and $b$.  This difference is preserved  through the transition maps  $H_0\text{VR}_{s}(X,d)\to
 H_0\text{VR}_{t}(X,d)$ for every $s<t$. Moreover, the first time this difference becomes zero is when $t=d_{\s}(a,b)$. 

Note that $d'(a,b)=d'_{\s}(a,b)$ since $a$ and $b$  minimize  $d'$.
 To prove the proposition we   analyze the following commutative diagram where all the columns and rows are exact:
 \[
\begin{tikzcd}
{\bigl[}d'_{\s}(a,b),\, d_{\s}(a,b)\bigr)\ar[hook]{d}\ar[hook]{r} &\mathcal{K}_X(d,d') \ar[hook]{d}
\ar[two heads]{r} &
\mathcal{K}_{X_{a\equiv b}}(\overline{d},\overline{d'}) \ar[hook]{d}
\\
 {\bigl[}0,\,d_{\s}(a,b)\bigr)\ar[hook]{r}\ar[two heads]{d} &
 H_0\text{VR}_{\bullet}(X,d)\ar[two heads]{r}\ar[two heads]{d} &
 H_0\text{VR}_{\bullet}(X_{a\equiv b},\overline{d})\ar[two heads]{d} \\
 {\bigl[}0,\,d'_{\s}(a,b)\bigr)\ar[hook]{r} &
 H_0\text{VR}_{\bullet}(X,d')\ar[two heads]{r} &
 H_0\text{VR}_{\bullet}(X_{a\equiv b},\overline{d'})
\end{tikzcd}
 \]
For $t<d'(a,b)$, the map
$H_0\text{VR}_{t}(X,d)\to
 H_0\text{VR}_{t}(X,d')$ is an isomorphism. It means that   $t=d'(a,b)$
 is the first $t$ for which $\mathcal{K}_X(d,d')$ is not trivial. This implies that the top exact sequence in this diagram is split.
\end{proof}

\subsection{Kernel barcode algorithm}
Based on Lemma~\ref{lem:splitbar}, we give an algorithm that computes the barcode
of $\mathcal{K}_X(d,d')$ in $O(n^2)$ time, where $n=|X|$. In
Section~\ref{sec:calc_alpha} we improve this to $O(n\log n)$ in the case we are most interested in. 

The algorithm uses a data structure maintaining an edge-weighted forest of rooted
trees on a fixed set of $n$ vertices, supporting at least the following operations: \MakeForest{$V, E$} returning a new forest $F$ consisting of the forest with vertices $V$ and weighted edges $E$, rooted at arbitrary vertices; \Link{$F, a, b, w$}, rerooting the tree of $a$ at $a$ and connecting it to a separate tree with an edge $a \to b$ with weight $w$; \Cut{$F, a$}, splitting a tree in two along the edge $a \to \mathrm{parent}(a)$; and \PathMax{$F, a, b$} returning the vertex $x$ whose parent edge $x \to \mathrm{parent}(x)$ is the heaviest on the path from $a$ to $b$, and its weight, where $a$ and $b$ must lie in the same tree. 
We call such a data structure a \emph{dynamic forest}. Link-cut
trees~\cite{sleator1981data} and top trees~\cite{alstrup2005maintaining} are
examples: the last three operations take $O(\log n)$ time, and \MakeForest{$V, E$}
takes $O(|V|\log|V|)$ time by repeated linking. In our implementation we use the
splay-tree version~\cite{sleator1985self} of link-cut trees for its better measured
performance, although this makes these bounds amortized.

Fix a \emph{sentinel value} $\lambda$ for $d$, that is, $\lambda<d(x_i,x_j)$ for all
$x_i,x_j\in X$; for example, $\lambda=-1$. The key idea of
Algorithm~\ref{alg:kernel} is to avoid recomputing minimal spanning trees (MSTs) at
each iteration: the dynamic forest, together with the sentinel value, maintains the
classes of the quotient spaces implicitly. By \MST{$d$} we mean the MST on the
vertex set $X$ with edge weights given by $d$.

\begin{algorithm}[ht]
  \caption{~}
  \label{alg:kernel}
  \KwIn{Distances $d, d'$ on $X = \{x_1,\dots,x_n\}$ with $d' \le d$}
  \KwOut{Barcode of $\mathcal{K}_X(d,d')$}
  $(p_i q_i, s_i)_{i=1}^{n-1} \gets$ edges of $\MST{$d'$}$, sorted by
    weight ascending \tcp*{births}
  $F \gets \MakeForest{$X, \MST{$d$}$}$\;
  \For{$i \gets 1$ \KwTo $n-1$}{
    $(y_i, e_i) \gets \PathMax{$F, p_i, q_i$}$ \tcp*{death, at $y_i \to \mathrm{parent}(y_i)$}
    $\Cut{$F, y_i$}$\;
    $\Link{$F, p_i, q_i, \lambda$}$ \tcp*{contract: $p_i \to q_i$}
  }
  \Return{Barcode $\{[s_i, e_i) : 1 \le i \le n-1,\ s_i < e_i\}$}\;
\end{algorithm}

\begin{theorem}
    Algorithm \ref{alg:kernel} computes the barcode of $\mathcal{K}_X(d,d')$.
\end{theorem}

\begin{proof}
   Let $X^{(i)}$ be $X$ with $p_jq_j$ contracted for all $j<i$, so its points are classes of $X$, with induced distances $d^{(i)}, d'^{(i)}$. By Kruskal's algorithm~\cite{kruskal1956shortest}, $p_iq_i$ is a shortest $d'$-edge between distinct classes. So $[p_i],[q_i]$ minimize $d'^{(i)}$, and $d'^{(i)}_\s([p_i],[q_i]) = s_i$. Applying Lemma~\ref{lem:splitbar} $n-1$ times, down to a single point, gives
  \[
    \mathcal{K}_X(d,d') \cong \textstyle\bigoplus_{i=1}^{n-1} \bigl[s_i,\, d^{(i)}_\s([p_i],[q_i])\bigr),
  \]
  so it remains to show $e_i = d^{(i)}_\s([p_i],[q_i])$.

  Let $d^{(i)}_\lambda$ be $d$ with $d(p_j,q_j)$ set to $\lambda$ for $j<i$. Since $\lambda$ lies below every distance, each class is connected by $\lambda$-edges, and $d^{(i)}_\lambda = d$ between classes. Contracting the classes therefore shows that $d^{(i)}_\s([p_i],[q_i])$ is the minimax path value of $d^{(i)}_\lambda$ between $p_i$ and $q_i$. By~\cite{gower1969minimum, hu1961maximum}, this is the heaviest edge on the $p_i$--$q_i$ path in any MST of $d^{(i)}_\lambda$. So it suffices that $F$, at the start of iteration $i$, is such an MST, since \PathMax then returns $e_i = d^{(i)}_\s([p_i],[q_i])$. This holds for $i=1$, since $F = \MST{$d$}$ and $d^{(1)}_\lambda = d$. Passing to $i+1$ lowers the weight of $p_iq_i$ to $\lambda$. Swapping $p_iq_i$ in for a heaviest edge on its path is exactly what \Cut and \Link do, and it yields an MST of $d^{(i+1)}_\lambda$~\cite[Thm.~3.4(ii)]{spira1975finding}. If $p_iq_i$ is already in $F$, the swap is just a reweighting.
\end{proof}

\begin{proposition}\label{prop:complexity1}
    Assuming constant distance queries, Algorithm~\ref{alg:kernel} uses $O(n^2)$ time and $O(n)$ space.
\end{proposition}

\begin{proof}
    Both minimum spanning trees are computed by array-based Prim's algorithm in $O(n^2)$ time and $O(n)$ space, computing each distance on demand rather than storing the edges. Sorting the births, \FuncSty{MakeForest}, and the $n-1$ iterations of the loop each take $O(n \log n)$ time, while the sorted births, $F$ and the resulting barcode each take $O(n)$ space.
\end{proof}

\section{Generalized premetrics (geometry of correlations)}
Let $L$ be an ordered  $\mathbb{R}$-vector space, i.e., a vector space with a partial order preserved by addition and by multiplication with positive scalars. A \emph{generalized premetric} on a set $X$ is a function $d\colon X\times X\to L$ such that $d(x,y)\geq 0$ and $d(x,x)=0$ for all $x,y\in X$; if moreover $d$ is symmetric, $d(x,y)=d(y,x)$ for all $x,y\in X$, we call $d$ a \emph{generalized distance}. For $L=\mathbb{R}$, with the standard order,  we drop the word ``generalized'' which coincides with the definition of a distance in Section~\ref{sec:kernel}.

Let $\Fin(\mathbb{R}^2)$ denote the set of finite point clouds in $\mathbb{R}^2$. For example, a pair of points  $x,y$ in $\mathbb{R}^n$ determine such a point cloud
\[
  \mathcal{C}(x,y)\coloneqq\{(x_1,y_1),\ldots,(x_n,y_n)\}\in\Fin(\mathbb{R}^2).
\]
Consequently, any function $\beta\colon\Fin(\mathbb{R}^2)\to L$ with $\beta\geq 0$ and $\beta(T)=0$ whenever 
 $T$ lies on the diagonal $\Delta\subset\mathbb{R}^2$
defines a generalized premetric
$ d(x,y)\coloneqq\beta\bigl(\mathcal{C}(x,y)\bigr)$
on $\mathbb{R}^n$ for every $n$. If moreover $\beta(\sigma T)=\beta(T)$ for all $T$, where $\sigma(u,v)=(v,u)$ is the transposition of $\mathbb{R}^2$, then $d$ is a generalized distance, since $\mathcal{C}(y,x)=\sigma\,\mathcal{C}(x,y)$. We now describe a setup that produces such functions.

\subsection{Parameter I, scalar product}
This parameter is a positive definite scalar product $\langle-|-\rangle$ on
$\mathbb{R}^2$. Such scalar products 
are
parametrized by triples of real numbers $(a,b,c)$ with
$a>0$ and $ac-b^2>0$, via
$\langle v|w\rangle=v^T\begin{bsmallmatrix} a & b\\ b & c\end{bsmallmatrix}w$.
Let $e=\begin{bsmallmatrix}1\\1\end{bsmallmatrix}$ and
$\lVert u\rVert=\sqrt{\langle u|u\rangle}$. The scalar product gives two
distances on $\mathbb{R}^2$:
\[
d(v,w)=\lVert v-w\rVert,\qquad
d'(v,w)=\frac{|\langle v-w|e\rangle|}{\lVert e\rVert}
=d\bigl(\proj_\Delta v,\proj_\Delta w\bigr),
\]
where $\proj_\Delta$ is the orthogonal projection onto the diagonal
$\Delta\subset\mathbb{R}^2$. 
Orthogonal projections are $1$-Lipschitz, so $d\geq d'$.
Each scalar product therefore gives an invariant $\alpha$, which assigns to a finite point cloud
$T$ in ${R}^2$ the persistence kernel of $d\geq d'$ restricted to $T$:
\[
  \alpha(T)\coloneqq\mathcal{K}_T(d,d').
\]

If $T\subset\Delta$, then $\proj_\Delta$ is the identity on $T$, so $d=d'$
on $T$, and $\alpha(T)=\mathcal{K}_T(d,d')=0$. Since $\mathcal{C}(x,x)\subset\Delta$, it follows that
$\alpha(\mathcal{C}(x,x))=0$ for every $x\in\mathbb{R}^n$.

The transposition $\sigma\colon\mathbb{R}^2\to\mathbb{R}^2$ is an isometry for the scalar product
$\begin{bsmallmatrix} a & b\\ b & c\end{bsmallmatrix}$ if and only if $a=c$. In that case $\alpha(T)=\mathcal{K}_T(d,d')$ and $\alpha(\sigma T)=\mathcal{K}_{\sigma T}(d,d')$ are  isomorphic for every finite point cloud
$T$ in $\mathbb{R}^2$. 
In particular $\alpha(\mathcal{C}(x,y))$ and $\alpha(\mathcal{C}(y,x))$ are isomorphic
for all $x,y\in\mathbb{R}^n$.

The invariant $\alpha$ is {\em ample} in the following sense: by varying the scalar product,
we can recover $T$ up to translation ($v \mapsto v + a$) and central inversion ($v \mapsto a - v$), at least for $T$ in general
position. This follows from
translations and  central inversions
 being isometries for every scalar product on $\mathbb{R}^2$.
A finite point cloud $T$ in $\mathbb{R}^2$ is in \emph{general position} if $x-y$ and $z-w$
are not parallel for any two distinct two-element sequences $(x,y)\neq (z,w)$ in $T$.
By Senechal's theorem~\cite[Theorem~1]{MR2463169}, such a $T$ is determined by its
difference set $T-T=\{x-y \mid x,y\in T\}$, up to translation and central inversion.

Let $T$ be in general position and let $(x,y)$ be a two element sequence in $T$  such that $x-y$ is not
parallel to the diagonal $\Delta$. Choose a scalar product for which $x-y\perp\Delta$,
so that $\proj_\Delta x=\proj_\Delta y$. Then
$\alpha(T)=\mathcal{K}_T(d,d')$ has a unique bar starting at $0$, and its length can be used to recover the length
of $x-y$. Varying the scalar product, we can therefore read off both the directions and
the lengths of the vectors in $T-T$ from the bars of $\alpha(T)$ that start
at $0$. This argument can be used to prove the following proposition.

\begin{proposition}
Let $S,T\subset\mathbb{R}^2$ be finite sets in general position such that no vector in
$S-S$ and   $T-T$ is parallel to $\Delta$. Then $\alpha(S)$ and $\alpha(T)$ are isomorphic  for every scalar product on $\mathbb{R}^2$
if and only if $S=T+a$ or $S=a-T$ for some $a\in\mathbb{R}^2$. In particular, $S$ and $T$
are then isometric with respect to every scalar product.
\end{proposition}

\subsection{Parameter II, density}
The second parameter is a density: a positive locally integrable function
$f\colon(0,\infty)\to(0,\infty)$. A density defines a distance on persistence modules and,
through hierarchical stabilization, an associated stable rank
$\widehat{\beta_0}$~\cite{MR4057607}. The stable rank assigns to each persistence module $V$
a function $\widehat{\beta_0}V\colon[0,\infty)\to[0,\infty)$ in $L_2([0,\infty))$, which we
regard as an ordered $\mathbb{R}$-vector space with the pointwise order. This is also an {\em ample}
 invariant: by varying the density, we can recover $V$ up to isomorphism from its
stable ranks~\cite[Theorem~9.1]{MR4057607}.

Each choice of the two parameters, namely a scalar product on $\mathbb{R}^2$ and a density, gives a
function $\beta\colon\Fin(\mathbb{R}^2)\to L_2([0,\infty))$:
\[
\beta(T)\coloneqq\widehat{\beta_0}\,\mathcal{K}_T(d,d')= \widehat{\beta_0}\alpha(T).
\]
We have $\beta(T)\geq 0$, and $\beta(T)=0$ whenever $T\subset\Delta$. Hence, for every $n$,
the function $(x,y)\mapsto\beta(\mathcal{C}(x,y))$ is a generalized premetric on
$\mathbb{R}^n$. If the scalar product is of the form
$\begin{bsmallmatrix} a & b\\ b & a\end{bsmallmatrix}$, then 
$\alpha(T)$ and $\alpha(\sigma T)$ are isomorphic, implying  $\beta(T)=\beta(\sigma T)$,
and so $(x,y)\mapsto\beta(\mathcal{C}(x,y))$ is a generalized distance.

Since both $\alpha$ and  $\widehat{\beta_0}$ are ample, we get that so is $\beta$:
\begin{proposition}
    Let $S,T\subset\mathbb{R}^2$ be finite sets in general position such that no vector in
$S-S$ and   $T-T$ is parallel to $\Delta$. Then 
$\beta(T)=\beta(S)$   for every scalar product on $\mathbb{R}^2$ and every density
if and only if $S=T+a$ or $S=a-T$ for some $a\in\mathbb{R}^2$. In particular, $S$ and $T$
are then isometric with respect to every scalar product.
\end{proposition}

\subsection{Parameter III, weight}
The last parameter is a \emph{weight}: a non-negative locally integrable function
$\phi\colon[0,\infty)\to[0,\infty)$. 

The first two parameters, a scalar product on $\mathbb{R}^2$ and a density,
represent finite subsets of $\mathbb{R}^2$ by functions $\beta(T)$ in the Hilbert
space $L_2([0,\infty))$. Together with a weight, they yield the semi definite
kernel $k(S,T)\coloneqq\int\beta(S)\,\beta(T)\,\phi\,dt$ on finite point clouds of
$\mathbb{R}^2$. We can then use, for example, the kernel score
$
  \int\bigl(\mathbb{E}_P\,\beta(S)-\beta(T)\bigr)^2\,\phi\,dt
$
to measure how well the distribution $P$ of a random finite point cloud $S$ in ${R}^2$
predicts an observed point cloud $T$~\cite{Gneiting01032007}. We are particularly interested in random point clouds of
the form $\mathcal{C}(x,y)$, with $x,y$ drawn from a distribution on $\mathbb{R}^n$.

The simplest invariant of this kind is obtained by integration,
$g\mapsto\int g\,\phi dt$, which gives
$\gamma\colon\Fin(\mathbb{R}^2)\to\mathbb{R}$:
\[
  \gamma(T)\coloneqq\int\beta(T)\,\phi dt=\int\widehat{\beta_0}\,\alpha(T)\,\phi dt.
\]
As before,
$\gamma(T)\geq 0$, and $\gamma(T)=0$ whenever $T\subset\Delta$. Hence
$(x,y)\mapsto\gamma(\mathcal{C}(x,y))$ is a premetric on $\mathbb{R}^n$. For scalar
products of the form $\begin{bsmallmatrix} a & b\\ b & a\end{bsmallmatrix}$, the invariant $\beta$
and therefore $\gamma$ are symmetric, so this premetric is a distance. Moreover, by linearity, for a random point cloud $T$ in $\mathbb{R}^2$ we have $ \mathbb{E}\,\gamma(T)=\int\mathbb{E}\,\beta(T)\,\phi\,dt$. 

Recall that integration is ample in the following sense: right-continuous piecewise constant
functions $g,h\colon[0,\infty)\to[0,\infty)$, such as stable ranks, agree if and
only if $\int g\,\phi\,dt=\int h\,\phi\,dt$ for every weight $\phi$. Since every
step in the construction of $\gamma$ is ample, we conclude:
\begin{theorem}
  Let $S,T\subset\mathbb{R}^2$ be finite sets in general position such that no
  nonzero vector in $S-S$ or $T-T$ is parallel to $\Delta$. Then $\gamma(S)=\gamma(T)$
  for every scalar product on $\mathbb{R}^2$, every density and every weight if and
  only if $S=T+a$ or $S=a-T$ for some $a\in\mathbb{R}^2$. In particular, $S$ and $T$
  are then isometric with respect to every scalar product.
\end{theorem}

Now fix the constant density $1$ and the weight $1$, and let the scalar product
on $\mathbb{R}^2$ be arbitrary. Then $\gamma(T)$ can be expressed through the
$0$-dimensional persistent homology of $T$ and of its projection onto the diagonal:
\[
  \gamma(T)=\int\Bigl(\widehat{\beta_0}\,H_0\mathrm{VR}_\bullet(T)-
\widehat{\beta_0}\,H_0\mathrm{VR}_\bullet(\proj_{\Delta}T)\Bigr)\,dt.
\]
Thus
the invariant $\gamma(T)$ records only information about 
the domain and the range of the map
$H_0\mathrm{VR}_\bullet(T)\to H_0\mathrm{VR}_\bullet(\proj_{\Delta}T)$,
and not how it maps bars to bars.
In this sense, $\gamma(T)$ is a weak invariant.

\subsection{Calculating $\alpha$} 
\label{sec:calc_alpha}
For arbitrary metrics $d \geq d'$ on a finite set $X$ with $|X| = n$, Algorithm~\ref{alg:kernel} computes the bar decomposition of the persistent kernel $\mathcal{K}_X(d,d')$ in $O(n^2)$ time (Proposition~\ref{prop:complexity1}). The $\alpha$ invariant is a special case where $X$ is a finite point cloud in $ \mathbb{R}^2$, $d$ is induced by a scalar product on $\mathbb{R}^2$, and $d'$ is obtained by projecting $X$ onto the diagonal. In this case we take advantage of the planar geometry: the minimum spanning tree with respect to
the Euclidean distance   \EMST{$T$}  is contained in the Delaunay triangulation, so it can be computed in $O(n \log n)$ time. For details, see Algorithm~\ref{alg:kernel_diag}.

\begin{algorithm}[ht]
  \caption{~}
  \label{alg:kernel_diag}
  \KwIn{$X = \{x_1,\dots,x_n\} \subset \mathbb{R}^2$, scalar product $\langle - | - \rangle$}
  \KwOut{Barcode of $\alpha(X)$}
  $(p_i q_i, s_i)_{i=1}^{n-1} \gets$ edges of $\MST{$\proj_\Delta X$}$, sorted by weight ascending \tcp*{births}
  Compute $R$ such that $G=R^TR$ by Cholesky factorization\;
  $F \gets \MakeForest{$X, \EMST{$RX$}$}$\;
  \For{$i \gets 1$ \KwTo $n-1$}{
    $(y_i, e_i) \gets \PathMax{$F, p_i, q_i$}$ \tcp*{death, at $y_i \to \mathrm{parent}(y_i)$}
    $\Cut{$F, y_i$}$\;
    $\Link{$F, p_i, q_i, \lambda$}$ \tcp*{contract: $p_i \to q_i$}
  }
  \Return{Barcode $\{[s_i, e_i) : 1 \le i \le n-1,\ s_i < e_i\}$}\;
\end{algorithm}

\begin{proposition}
    Algorithm~\ref{alg:kernel_diag} computes $\alpha(X)=\mathcal{K}_X(d,d')$, where $d$ is induced by an inner product with gram matrix $G$, and $d'=d(\proj_\Delta x, \proj_\Delta y)$, in $O(n \log n)$ time and $O(n)$ space.
\end{proposition}

\begin{proof}
    An MST of $d'$ is obtained by simply sorting the projected points along the diagonal and connecting consecutive points. This is dominated by $O(n \log n)$ operations for the sort.

    Since the Gram matrix, $G$, is symmetric and positive definite, the Cholesky factorization exists. The gram matrix is always $2 \times 2$, so the factorization happens in constant time, and building $RX$ is linear in $n$.
    
    Now, $d(x,y)=d_2(Rx,Ry)$ where $d_2$ is the Euclidean distance. Since the $x \mapsto Rx$ is an isometry, we have that \EMST{$RX$} is an MST for $d$. From \cite{shamos1975closest}, \EMST{$RX$} can be constructed in $O(n \log n)$ time via Delaunay triangulation.

    Since we have  MSTs for $d$ and $d'$, respectively, we can proceed as in Algorithm~\ref{alg:kernel} from the loop onward, where the remaining steps cost $O(n \log n)$ time in total.

    For the space bound, storing $R$ is constant and the EMST requires the Delaunay triangulation, which uses $O(n)$ space \cite{fortune1986sweepline, deberg2008computational}. Storing $RX$ requires $O(n)$ memory, as do the MST edges for $d'$. The rest is as in Proposition~\ref{prop:complexity1}.
\end{proof}

As a remark, if $d'$ is induced by some  inner product, and not obtained through a projection onto the diagonal, then  one can of course replace the first step of Algorithm~\ref{alg:kernel_diag} by another Cholesky factorization and EMST, this time for $d'$.

\begin{figure}[t]
    \centering
    \includegraphics[width=\linewidth]{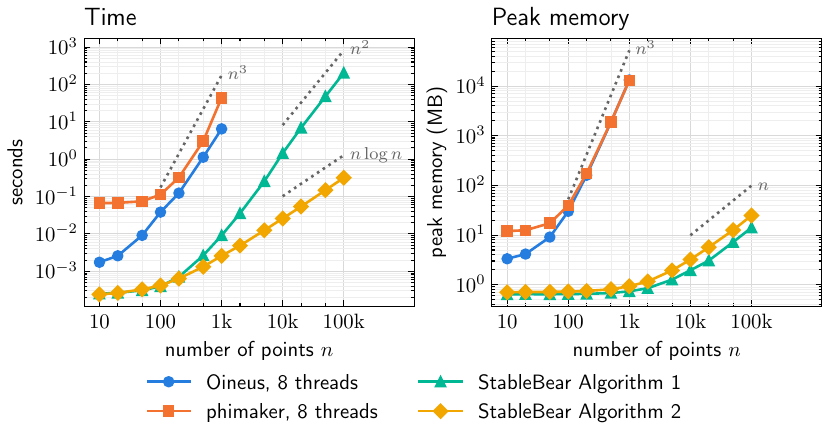}
    \caption{Comparison of runtime and peak memory usage between Oineus, phimaker, and Stablebear. All experiments were carried out on an Intel Core i7-13700F workstation with 32 GB DDR5 memory. The runs of Oineus and phimaker each use 8 threads since this corresponds to the number of high-performance cores on the test system. For StableBear, the parallelization of the kernel computation is at the level of all observations as opposed to a single observation. Therefore, only one thread is active for the benchmark in this case.}
    \label{fig:runtime}
\end{figure}

We have implemented Algorithms~\ref{alg:kernel} and \ref{alg:kernel_diag} in StableBear. We compare our implementation against Oineus \cite{morozov2020Lockfree, nigmetov2023topologicaloptimizationbigsteps} and phimaker\footnote{\url{https://github.com/tomchaplin/phimaker}}, the latter of which implements the algorithm of \cite{MR2807543}. To our knowledge, these are the only other software packages implementing persistent kernels directly. We can see in Figure \ref{fig:runtime} that StableBear beats Oineus and phimaker significantly on both runtime and memory footprint across the whole range of point cloud sizes tested.

\section{Relation to  Pearson correlation}
Pearson correlation is a standard measure of dependence. For observation vectors
$x$ and $y$ in $\mathbb{R}^n$ scaled to unit empirical variance (with divisor $n$), the sample Pearson correlation is 
$r=(x - \bar{x}) \cdot (y - \bar{y})/n$,
where $\cdot$ is the standard scalar product and $\bar{z}$ denotes the mean of the entries of $z$. 
We show how the slope of $\gamma$,
for a rather
restrictive family of parameters, estimates the local-scatter contribution to $1-\rho$, where $\rho$ is the population Pearson correlation. For three observations, we also show how to recover $r$ exactly from the kernel barcode.

First, take the density $f\colon(0,\infty)\to(0,\infty)$, $f(r)=2r$.
Integrating the stable rank with respect to the induced distance gives
\[
\int\widehat{\beta_0}\Bigl(\bigoplus_i[b_i,e_i)\Bigr)\,dt=\sum_i\bigl(e_i^2-b_i^2\bigr).
\]

Second, equip $\mathbb{R}^2$ with the scalar product given by
$\frac{1}{1+b}\begin{bsmallmatrix}1&b\\ b&1\end{bsmallmatrix}$ for $-1<b<1$, and set
$\varepsilon\coloneqq\frac{1-b}{1+b}$, $s\coloneqq\frac{x+y}{\sqrt2}$ and
$a\coloneqq\frac{x-y}{\sqrt2}$. The distances $d$ and $d'$ are then
\[
d\bigl((x_1,y_1),(x_2,y_2)\bigr)^2=(s_1-s_2)^2+\varepsilon(a_1-a_2)^2,\qquad
d'\bigl((x_1,y_1),(x_2,y_2)\bigr)^2=(s_1-s_2)^2,
\]
so $d$ decreases monotonically to $d'$ as $\varepsilon\to0$. To see how
$\gamma$ behaves in this limit, let
$T=\{(x_1,y_1),\dots,(x_n,y_n)\}\subset\mathbb{R}^2$ with 
all different   $s_i$. Let $\sigma$ be the permutation so that
$s_{\sigma(1)}<s_{\sigma(2)}<\cdots <s_{\sigma(n)}$.
For $\varepsilon$ small enough, 
\[
\mathcal{K}_T(d,d')\cong \bigoplus_{i=1}^{n-1}\Bigl[\,|s_{\sigma{(i)}}-s_{\sigma{(i+1)}}|,\ \sqrt{(s_{\sigma(i)}-s_{\sigma(i+1)})^2+\varepsilon(a_{\sigma(i)}-a_{\sigma(i+1)})^2}\,\Bigr),
\]
hence
\[
\gamma_{\varepsilon}(T)=\int\widehat{\beta_0}\,\mathcal{K}_T(d,d')\,dt=\varepsilon\sum_{i=1}^{n-1}(a_{\sigma(i)}-a_{\sigma(i+1)})^2
\quad\text{and}\quad
\lim_{\varepsilon\to0}\frac{\gamma_{\varepsilon}(T)}{\varepsilon}=\sum_{i=1}^{n-1}(a_{\sigma(i)}-a_{\sigma(i+1)})^2.
\]

Now suppose that the observations are independent copies of a random pair $(x,y)$ with $\operatorname{Var}(x)=\operatorname{Var}(y)=1$ and Pearson correlation $\rho$. In the coordinates defined above, $1-\rho$ is the variance of the signed offset $a$. The law of total variance separates two contributions:
\[
  1-\rho\ =\ \operatorname{Var}(a)\ 
  =\ \underbrace{\mathbb E[\operatorname{Var}(a\mid s)]}_{\text{local scatter}}\qquad 
   +\underbrace{\operatorname{Var}(\mathbb E[a\mid s])}_{\text{variation of the mean offset}}.
\]
To estimate the local scatter, we use the slope of $\gamma_\varepsilon(T_n)$ at $\varepsilon=0$, normalized by the number of observations as follows.

The above argument and sketch of the proof of the following theorem is based on \cite{rice1984bandwidth, chatterjee2021new}.

\begin{figure}[t]
    \centering \includegraphics[width=\linewidth]{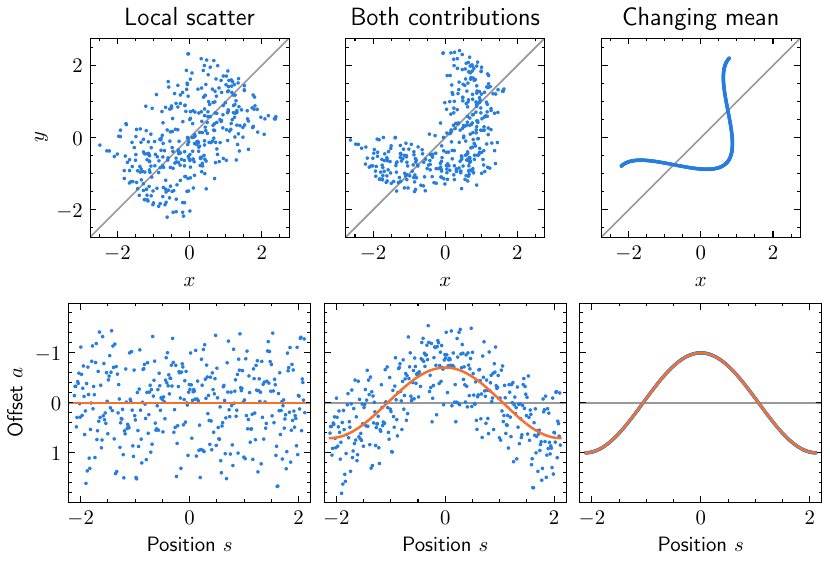}
\caption{Three clouds of 360 points constructed to have the same sample Pearson correlation, $r=0.5$. The upper panels show the paired observations and the diagonal. The lower panels show the signed offsets and the designed mean curves. In the corresponding population models the local-scatter contributions are $0.50$, $0.25$ and $0$, respectively. The finite-cloud slopes $L_n$ are $0.4833$, $0.2417$ and $0.000076$.}\label{fig:local-scatter}
\end{figure}

\begin{theorem}\label{thm:local-scatter}
Let $T_n$ consist of the first $n$ observations and suppose the distribution of $s$ has no atoms. Then the normalized kernel slope
\[
  L_n:=\frac{1}{2n}\lim_{\varepsilon\downarrow0}
       \frac{\gamma_\varepsilon(T_n)}{\varepsilon}
\]
converges almost surely to $\mathbb E[\operatorname{Var}(a\mid s)]$ as $n\to\infty$.
\end{theorem}
\begin{proof}[Proof (sketch)]
Note that $L_n$ compares the signed offsets of observations that are neighbors along the diagonal. Given their positions, the expected squared difference between two neighboring offsets is the sum of their two local variances and the squared difference between their mean offsets. As the sample grows, the squared changes in mean between neighbors make a vanishing contribution to $L_n$, even when the mean offset varies substantially across the cloud. The limiting slope therefore measures the average local scatter. In particular, when the mean offset is constant, $1-L_n$ converges almost surely to $\rho$. Figure~\ref{fig:local-scatter} illustrates the distinction: all three clouds have sample Pearson correlation $0.5$, yet their normalized slopes are $0.48$, $0.24$ and nearly zero, respectively.
\end{proof}

Theorem~\ref{thm:local-scatter} relates the limiting kernel slope to one component of population Pearson correlation. For three observations, the kernel barcode determines the sample Pearson correlation exactly. 
To state this result, center each of the two non-constant observation vectors and divide it by its Euclidean norm, obtaining unit vectors $p,q\in\mathbb R^3$ with $r=p\cdot q$. On the point cloud $\mathcal{C}(p,q)\subset\mathbb R^2$, let $d$ be Euclidean distance and $d'$ the distance after orthogonal projection onto the diagonal. 

\begin{proposition}
For three observations, the barcode of $\mathcal{K}_{\mathcal C(p,q)}(d,d')$ determines $r$. If $-1<r<1$, it has exactly two nonempty bars. If their starting times are $g$ and $h$, in either order, then
\begin{equation}\label{eq:three}
  % \boxed{\displaystyle r=\frac{2}{3}(g^2+gh+h^2)-1}.
  r=\frac{2}{3}(g^2+gh+h^2)-1
\end{equation}
An empty barcode identifies $r=1$; a nonempty barcode in which all bars start at zero identifies $r=-1$.
\end{proposition}

\section{Triangular relations}

\begin{figure}[t]
    \centering
    \includegraphics[width=\linewidth]{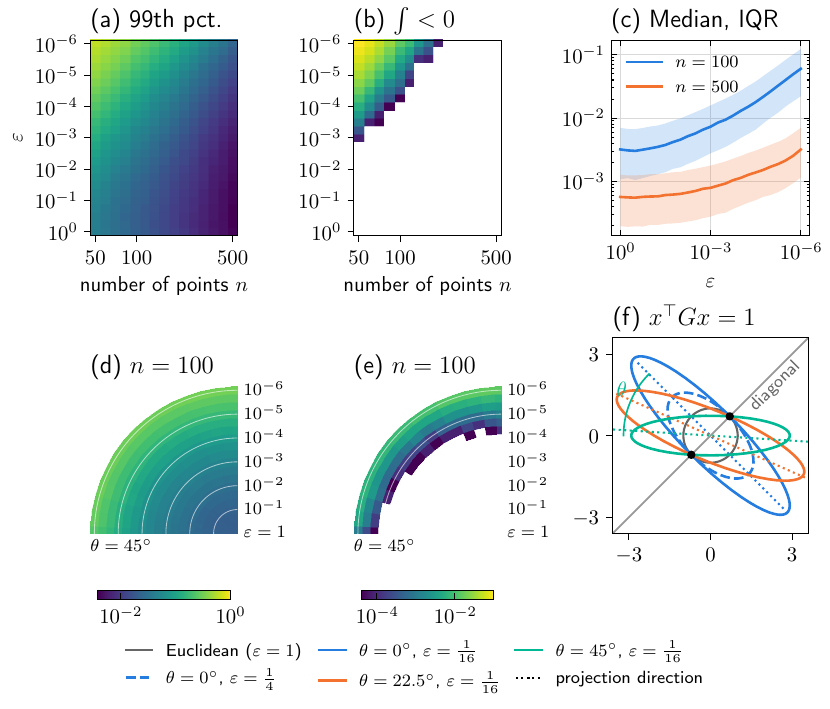}
    \caption{\textbf{(a)} 99th percentile of the relative error, $E_{\mathrm{rel}}$; \textbf{(b)} Proportion of $\gamma$ failures among all simulations; \textbf{(c)} Median and interquartile ranges for $E_{\mathrm{rel}}$ for varying $\varepsilon$ with fixed number of points, $n$; \textbf{(d)}, 99th percentile relative errors for varying $\varepsilon$ and $\theta$ for fixed $n=100$; \textbf({e}) $\gamma$ failures for $(\varepsilon, \theta)$-sweep and fixed $n=100$; \textbf{(f)} Unit balls for some representative $(\varepsilon, \theta)$.}
    
    %(a) 99th percentile of $\int |(xy+yz-xz)_{<0}|/\int xz$, (b) fraction of $\int xy+yz-xz < 0$, (c) median $\int |(xy+yz-xz)_{<0}|/\int xz$ for failing triplets, (d) $G=R(\theta)\operatorname{diag}(1,\varepsilon) R(\theta)^\top$, with $\theta$ measured from diagonal, 99th percentile as in (a). (e) same sweep as in (d) with the same quantity as in (b). (f) some representative unit balls.}
    \label{fig:triangle}
\end{figure}

Distances satisfying the triangle inequality are particularly desirable, mainly because of stability and computability. For instance, persistent homology of such distances is stable with respect to the
Gromov--Hausdorff distance, and the triangle inequality often makes
nearest-neighbor search more efficient. The geometry induced by a distance satisfying the triangle inequality is also easier to interpret. It is therefore desirable that, 
for a large set of our
parameters (a scalar product on $\mathbb{R}^2$, a density and a weight),
the induced distance on $\mathbb{R}^n$ violates the triangle inequality
only on a small set of triples of points. Experiments suggest that the
triangle inequality holds surprisingly often, but we do not yet have a
mathematical explanation for this and leave it for future research. For our experiments, we will use density 1 and weight 1, while varying the scalar product.

% Below we describe an  experiment supporting the expectation that this
% set of parameters is indeed large. Let us vary only  the scalar product, choosing
% both density and weight to be 1.

% In the experiments we showcase here, both density and weight are chosen to be 1. We vary, however, the scalar product.

To measure failures of the triangle inequality, we draw 25,000 triplets of vectors $(u,v,w)$ uniformly from the unit cube in $\mathbb{R}^n$ for each parameter choice considered. Let $f_{uv}$ be $\widehat{\beta_0} \mathcal{C}(u,v)$, and similarly for $f_{vw}$ and $f_{uw}$. For our $\gamma$ premetric, the triangle inequality requires that $\int (f_{uv}+f_{vw}-f_{uw})$ is nonnegative. One can also ask for the stronger requirement that $f_{uw} \leq f_{uv}+f_{vw}$ pointwise.
We call the first failure mode a \emph{$\gamma$ failure}, and the second failure mode \emph{$\beta$ failure}. The latter we quantify via the \emph{relative error},
\[
    E_{\mathrm{rel}} \coloneqq \frac{\int |\min\{ (f_{uv}+f_{vw} -f_{uw}), 0\} | \, dt}{\int f_{uw} \, dt}.
\]

We begin by investigating the effect of varying $\varepsilon \in (0, 1)$ for the scalar product $G=\begin{bsmallmatrix} 1 & b \\ b & 1 \end{bsmallmatrix}$ where $b=(1-\varepsilon)/(1+\varepsilon)$. As can be seen in Figure~\ref{fig:triangle}(a)--(c), as long as $\varepsilon$ is not too small, the relative error is generally small, and $\gamma$ failures are rare. In fact, for $\varepsilon > 10^{-2}$, we did not observe a single $\gamma$ failure.

Next, we consider more general scalar products. Let $G$ again be the Gram matrix. Then, we can write $G=R(\theta) \operatorname{diag}(1,\varepsilon) R(\theta)^\top$, where $R(\theta) \in \mathbb{R}^{2 \times 2}$ is the rotation matrix for the angle $\theta$. Figure~\ref{fig:triangle}(f) shows how the unit ball is affected by varying $\varepsilon$ and $\theta$. In Figure~\ref{fig:triangle}(d)--(e), we again see that $\varepsilon$ essentially determines the error, and that $\theta$ has little or no effect.

\section{Conclusion}

Vectors in $\mathbb{R}^n$ are traditionally compared through a limited number of distances, such as the $L_p$ or cosine distances. Our message is that parameter-driven homological modeling can be used to construct a much richer space of distances on $\mathbb{R}^n$. 
We propose a space of geometrically motivated parameters, which remarkably often lead to distances satisfying the triangle inequality. 

On the computational side, we have given efficient algorithms to compute homological invariants based on the proposed parameters. These algorithms show state-of-the art performance in our implementation in \emph{StableBear}.

\section{Use of AI tools}
AI language models assisted with editing, literature search, proof steps,
simplifying arguments, algorithm design, and code for the implementation and
experiments. The authors checked all such contributions, verified all results,
and take full responsibility for the contents of this paper.

\bibliography{references_paper}

\end{document}